\documentclass[11pt]{article}
\usepackage[margin=1in]{geometry}
\usepackage{amsmath,amssymb,amsthm}
\usepackage{url}
\newtheorem{theorem}{Theorem}
\newtheorem{corollary}{Corollary}

\newtheorem{lemma}{Lemma}
\theoremstyle{remark}
\newtheorem{remark}{Remark}
\newcommand{\R}{\mathbb R}
\title{Standard Quadratic Programming Is NP-Hard with One Negative Direction}
\author{Yilin Chen\qquad Yong Xia\\[4pt]
\small School of Mathematical Sciences, Beihang University, Beijing, China}
\date{}
\begin{document}
\maketitle

\begin{abstract}
We prove NP-hardness in the binary encoding model for the exact threshold
problem in standard quadratic programming, even when the
objective matrix and its restriction to the tangent space of the simplex
each have exactly one negative eigenvalue. The reduction from Subset Sum
uses \(4n-1\) simplex coordinates for an instance with \(n\ge2\) integers and
has an explicit decision gap. The same construction gives a direct
proof of the known NP-hardness of box-constrained quadratic minimization
with a linear term and one negative eigenvalue. For homogeneous quadratic minimization over
the \(\ell_1\) unit ball, the exact threshold problem is polynomial-time
solvable with at most one negative eigenvalue and NP-hard with exactly
two. Allowing a linear term yields NP-hardness with one negative
eigenvalue. The simplex reduction also shows that, for rational
symmetric matrices, deciding copositivity or strict copositivity is
co-NP-complete with exactly two negative eigenvalues; with at most one,
both are polynomial-time solvable.
\end{abstract}

\section{Introduction}
A standard quadratic program (StQP) minimizes a quadratic form over the
standard simplex:
\[
v_\Delta(Q)=\min\{p^TQp:p\in\Delta_N\},\qquad
\Delta_N=\{p\in\mathbb R_+^N:e^Tp=1\}.
\]
Here \(Q\) is symmetric, \(e\) is the all-ones vector, and all input data
are rational and encoded in binary. We consider the exact threshold
problem of deciding whether \(v_\Delta(Q)\le\tau\).
The Motzkin--Straus formulation relates StQP to the maximum clique
problem~\cite{MS65}. The copositive reformulation and comparisons
of tractable bounds have been studied in~\cite{BdK02,BLT08}.
Recent work includes exactness of the doubly nonnegative
relaxation~\cite{GY22}, a sequential method for StQP~\cite{JSF26},
and a progressive mixed-integer approach to indefinite quadratic
programming~\cite{ZHP26}. Bomze and de Klerk~\cite{BdK02} gave a
polynomial-time approximation scheme in relative range accuracy.
For quadratic programming with a fixed number of negative eigenvalues,
Vavasis~\cite{Vav92} gave an approximation algorithm in the same accuracy
measure with polynomial dependence on \(1/\varepsilon\), based on a
simultaneous diagonalization that may be irrational. Del
Pia~\cite{DP26} obtained an algorithm with the same guarantee on a
Turing machine, with running time polynomial in the binary input size,
the encoding length of \(\varepsilon\), and \(1/\varepsilon\).
Here the decision concerns an exact rational threshold, and the
separation in the reduction can be exponentially small in the input
length. Unless \(\mathrm P=\mathrm{NP}\), a separation that is small
relative to the range of the objective is unavoidable: combined with a
polynomial-time reduction from an NP-hard problem to quadratic programs
over polytopes with one negative eigenvalue whose separation is at least
an inverse-polynomial fraction of that range, the algorithm
of~\cite{DP26} would solve the NP-hard problem in polynomial time.

Pardalos and Vavasis~\cite{PV91} proved that a single negative eigenvalue
suffices for NP-hardness of quadratic programming over general
polyhedra. Their construction uses additional linear constraints.
This leaves a more restrictive question: does one negative direction
suffice when the feasible set is the standard simplex? On the simplex
the intrinsic curvature is given by the restriction of \(Q\) to
\(e^\perp=\{d:e^Td=0\}\). We give a reduction from Subset Sum for which
both \(Q\) and this restriction have exactly one negative eigenvalue.
The construction uses a single negative square, a linear number of
auxiliary coordinates, and an explicit decision gap. The reduction
allows coefficients whose magnitudes grow exponentially with the
dimension and establishes NP-hardness in the binary encoding model.
In contrast to these unrestricted StQP instances, two graph-derived
Motzkin--Straus formulations admit polynomial-time solution for a
fixed number of negative eigenvalues~\cite{MP15}. The core of the
construction also gives a direct reduction for quadratic minimization
with a linear term over the unit box with one negative eigenvalue
(Corollary~\ref{cor:box}); for box constraints, this hardness is
attributed in~\cite{HCR21} to~\cite{PV91,Vav91}.

We also consider quadratic optimization over the \(\ell_1\) unit ball,
for which standard quadratic reformulations and semidefinite bounds
have been studied in~\cite{BFR07,Xia13}. Variable splitting preserves
the negative index but leads to a special class of StQP matrices.
For a homogeneous objective, we prove a polynomial-time threshold
test with at most one negative eigenvalue and NP-hardness with exactly
two. With a linear term, hardness already holds with one negative
eigenvalue.

The threshold problem is also a copositivity test: \(v_\Delta(Q)\le\tau\)
holds exactly when \(Q-\tau ee^T\) is not strictly copositive. For
matrices with one negative eigenvalue, copositivity tests reduce to two
convex programs built from a spectral decomposition~\cite{Jar13,CCHP20},
and a polynomial-time test on polyhedral cones under a full-rank
assumption is given in~\cite{Din96}. Lemma~\ref{lem:cop1} gives an
exact rational version, which contains the polynomial case of
Theorem~\ref{thm:ball}, and Lemma~\ref{lem:two} shows that in the
instances of Theorem~\ref{thm:main} the threshold is positive and
\(Q-\tau ee^T\) has two negative eigenvalues. Deciding copositivity is co-NP-complete in
general~\cite{MK87}, and the reduction of~\cite[Theorem~2]{DP23} for
unboundedness of quadratic programs with linear constraints already uses
an objective with two negative eigenvalues. Combining
Lemmas~\ref{lem:cop1} and~\ref{lem:two} with Theorem~\ref{thm:main} places this hardness on
the nonnegative orthant itself: copositivity and strict copositivity are
decidable in polynomial time with at most one negative eigenvalue and
co-NP-complete with exactly two (Corollary~\ref{cor:cop}).

All minimization threshold problems shown NP-hard in this paper are in
NP by~\cite{Vav90}, using the lift \(x=u-v\), \(u,v\ge0\),
\(e^T(u+v)\le1\) for the \(\ell_1\) ball, and their eigenvalue
conditions can be checked in polynomial time; hence they are
NP-complete. The algebraic reductions, threshold equivalences, eigenvalue counts, and
output-size bounds underlying Lemma~\ref{lem:prefix},
Theorems~\ref{thm:main} and~\ref{thm:ball}, and Corollaries~\ref{cor:box}
and~\ref{cor:l1} have been formalized in Lean~4.\footnote{Source code:
\url{https://github.com/cswindows2010-sudo/stqp-lean-public}, commit
\texttt{65cab02}. Lemmas~\ref{lem:cop1} and~\ref{lem:two}, Remark~\ref{rem:cop}, Corollary~\ref{cor:cop}, and
running times on a Turing machine are not formalized.}

\section{A reduction on the standard simplex}

The reduction rests on a quadratic function with a single negative
square that vanishes at binary points and grows with the distance from
them. For \(n\ge2\), set
\[
w_i=4^{i-1},\qquad W_i=\sum_{j<i}w_j,\qquad
S_i(x)=\sum_{j<i}w_jx_j,\qquad g_i(x)=S_i(x)-W_i(1-x_i).
\]
Expanding \((w^Tx)^2\) produces the products \(x_iS_i(x)\), and prefix
variables \(y_i\), indexed by \(i=2,\ldots,n\), stand for these products
in
\[
F(x,y)=\sum_{i=1}^n w_i^2x_i+2\sum_{i=2}^n w_iy_i-(w^Tx)^2 .
\]
Write \([\xi]_+=\max\{\xi,0\}\). The smallest prefix variables allowed by
the bounds \(y_i\ge0\) and \(y_i\ge g_i(x)\) give
\(\psi(x)=F\bigl(x,([g_i(x)]_+)_{i=2}^n\bigr)\).

\begin{lemma}\label{lem:prefix}
For every \(x\in\{0,1\}^n\), \(\psi(x)=0\). For every \(x\in[0,1]^n\),
\[
\psi(x)\ge\frac16\operatorname{dist}_1\bigl(x,\{0,1\}^n\bigr).
\]
\end{lemma}

\begin{proof}
For binary \(x\) we have \([g_i(x)]_+=x_iS_i(x)\): if \(x_i=1\), then
\(g_i(x)=S_i(x)\ge0\), and if \(x_i=0\), then \(g_i(x)=S_i(x)-W_i\le0\).
Expanding the square and using \(x_i^2=x_i\) gives \(\psi(x)=0\).
For \(x\in[0,1]^n\), the inequalities \(0\le S_i(x)\le W_i\) give the
identity below, and the minimum in it is at most the convex combination
of its two arguments with weights \(1-x_i\) and \(x_i\):
\[
x_iS_i(x)-[g_i(x)]_+
=\min\{x_iS_i(x),(1-x_i)(W_i-S_i(x))\}
\le W_i x_i(1-x_i).
\]
Consequently, expanding the square
and using \(W_i\le w_i/3\) gives
\[
\psi(x)\ge\frac13\sum_i w_i^2 x_i(1-x_i)
\ge\frac13\sum_i x_i(1-x_i)
\ge\frac16\operatorname{dist}_1(x,\{0,1\}^n).
\]
\end{proof}

\begin{theorem}\label{thm:main}
The exact StQP threshold problem with binary-encoded rational data
is NP-hard even
when \(Q\) and its restriction to \(e^\perp\) both have exactly one
negative eigenvalue. For \(n\ge2\), the reduction from Subset Sum with
\(n\) integers uses \(4n-1\) simplex coordinates.
\end{theorem}

\begin{proof}
From a Subset Sum instance we construct a rational pair \((Q,\tau)\).
We obtain \(Q\) as the matrix of a quadratic form \(G\), which must meet
three requirements. Two come from the target problem:
(i) \(Q\) has exactly one negative eigenvalue, and (ii) \(G\) is homogeneous, since the objective
of a standard quadratic program is \(p^TQp\). The third comes from the
reduction: (iii) \(p^TQp<\tau\) for some \(p\in\Delta_N\) when the
instance is feasible, and \(p^TQp>\tau\) for all \(p\in\Delta_N\) when
it is not. We first design \(G\) with these requirements in mind and then verify
(ii), (i), the two halves of (iii), and the encoding length in turn.

\paragraph{Construction.}
Let the Subset Sum instance consist of positive integers
\(a_1\ge\cdots\ge a_n\), sorted in this order, where \(n\ge2\), and an
integer target \(b\); instances with \(n=1\)
are decided directly and replaced by a fixed instance with \(n=2\) and
the same answer. We use \(w_i\), \(W_i\), \(S_i\), \(g_i\), \(F\), and
\(\psi\) from Lemma~\ref{lem:prefix}, and put \(W=\sum_i w_i\) and
\(A=\sum_i a_i\). The coordinates are \(x,u\in\R^n\),
\(y,z\in\R^{n-1}\) indexed by \(i=2,\ldots,n\), and a final coordinate
\(t\), collected in \(s=(x,u,y,z,t)\in\R^{4n-1}\). The form \(G\) is
assembled from three parts:
the core quadratic \(F\), a penalty on the conditions that the simplex
cannot express, and a square that makes the linear part of \(F\)
homogeneous. This linear part is
\[
\ell(s)=\sum_i w_i^2x_i+2\sum_{i=2}^n w_i y_i,\qquad\text{so that}\qquad
F(x,y)=\ell(s)-(w^Tx)^2 .
\]
For (i), the only nonconvex term of \(F\) is the single square
\((w^Tx)^2\); the usual penalty \(\sum_i x_i(1-x_i)\) would contribute
\(n\) negative squares. For the binary part of (iii), \(F\) should
vanish at binary points and grow with the distance from them, since
for \(0<b<A\) the fractional point \(x=(b/A)e\) satisfies \(a^Tx=b\);
Lemma~\ref{lem:prefix} gives both properties at the smallest admissible
prefix variables.

Let \(B=n+\sum_{i=2}^n W_i\),
\(\Delta^B=\{s\ge0:e^Ts=B\}\), and \(\sigma(s)=e^Ts/B\), so that
\(\sigma\equiv1\) on \(\Delta^B\). The residual
\(r(s)=(x+u-e,\ y-z-g(x),\ a^Tx-b)\), with \(g(x)\) indexed by
\(i=2,\ldots,n\), is penalized for the remaining part of (iii): since
\(u,z\ge0\), its vanishing gives \(x\le e\), \(y\ge g(x)\), and
\(a^Tx=b\), which are not constraints of the simplex. For (ii), we
multiply each constant term of \(r\) by \(\sigma(s)\). With
\(\bar g_i(x)=S_i(x)+W_ix_i\), the linear part of \(g_i(x)=\bar g_i(x)-W_i\),
this gives the linear map
\[
r_{\rm hom}(s)=\Bigl(x+u-\sigma(s)e,\ \bigl(y_i-z_i-\bar g_i(x)+W_i\sigma(s)\bigr)_{i=2}^n,\ a^Tx-b\sigma(s)\Bigr).
\]
For (i), the linear part \(\ell\) is instead
placed inside a square, since multiplying it by \(\sigma\) in the same
way would add a negative square. Define the quadratic form
\[
G(s)=M\|r_{\rm hom}(s)\|_2^2+
             \frac{(\Lambda\sigma(s)+\ell(s))^2}{2\Lambda}-(w^Tx)^2 ,
\]
where, with \(L=BW^2+2W\) and \(U=2BW^2\),
\[
M=3A(L+1)^2,\qquad \Lambda=12AU^2+1 .
\]
For the no half of (iii), the weight \(M\) makes the penalty dominate
the first-order error terms; for the yes half, \(\Lambda\) makes the error term in \eqref{eq:Gsimplex}
below smaller than half of the gap. Let \(Q_0\) be the symmetric matrix
with \(G(s)=s^TQ_0s\), which exists by (ii), and set
\[
Q=B^2Q_0,\qquad \tau=\frac\Lambda2+\frac1{24A}.
\]

\paragraph{A homogeneous quadratic.}
We first verify (ii). The function \(\sigma\) is linear, so \(r_{\rm hom}\) and
\(\Lambda\sigma+\ell\) are linear maps. Hence \(G\) is a sum of squares of
linear forms minus \((w^Tx)^2\), a quadratic form in \(s\), and
\(p^TQp=G(Bp)\). Thus \(v_\Delta(Q)\) is the minimum of \(G\) over
\(\Delta^B\). Since \(\sigma\equiv1\) there, \(r_{\rm hom}=r\) on
\(\Delta^B\), and expanding the square gives
\begin{equation}\label{eq:Gsimplex}
G(s)=\frac\Lambda2+\Phi(s)+\frac{\ell(s)^2}{2\Lambda},\qquad
\Phi(s)=F(x,y)+M\|r(s)\|_2^2 .
\end{equation}

\paragraph{Exactly one negative eigenvalue.}
Next we verify (i). Since \((w^Tx)^2\) is the only negative square in \(G\), the form
\(G\) is positive semidefinite on the hyperplane \(\{s:w^Tx=0\}\), so its
negative index is at most one. The positive squares
could still dominate \((w^Tx)^2\) in every direction, so we exhibit a
direction on which all of them vanish. To find a negative
direction in \(e^\perp\), impose \(e^Td=0\), \(r_{\rm hom}(d)=0\),
and \(\ell(d)=0\). With the coordinate-sum equation imposed, the residual
equations reduce to
\[
d_u=-d_x,\qquad d_{y_i}-d_{z_i}=\bar g_i(d_x)=S_i(d_x)+W_i d_{x,i},\qquad
a^Td_x=0.
\]
Take \(d_x=(a_2,-a_1,0,\ldots,0)\), so that \(a^Td_x=0\) and
\(w^Td_x=a_2-4a_1<0\), since \(a_1\ge a_2>0\).
Set \(d_u\) and the differences as above. A common increment to
\(d_{y_2}\) and \(d_{z_2}\) sets \(\ell(d)=0\) without changing those
equations. The free coordinate \(d_t\) then closes the coordinate-sum
equation. Thus \(G(d)=-(w^Td_x)^2<0\) for \(d\in e^\perp\).
The negative index is exactly one on the tangent space and in the
ambient space, since the former is a subspace of the latter.
The same holds for \(Q=B^2Q_0\).

\paragraph{Yes instances.}
For the first half of (iii), suppose a binary \(x\) satisfies \(a^Tx=b\). Take \(u=e-x\) and let
\(y,z\) be the positive and negative parts of \(g(x)\), respectively.
Then \(e^T(y+z)\le\sum_{i=2}^n W_i\), so \(t\) can complete the sum to \(B\),
and all residuals vanish. Since \(y=([g_i(x)]_+)_{i=2}^n\),
Lemma~\ref{lem:prefix} gives \(F(x,y)=\psi(x)=0\), so \(\Phi(s)=0\).
Every coefficient of \(\ell\) lies between zero and \(2W^2\), and the
nonnegative coordinates sum to \(B\); hence \(|\ell(s)|\le U\) on
\(\Delta^B\). By \eqref{eq:Gsimplex},
\[
G(s)\le\frac\Lambda2+\frac{U^2}{2\Lambda}<\frac\Lambda2+\frac1{24A}=\tau .
\]

\paragraph{No instances.}
For the second half of (iii), suppose the instance is infeasible.
Let \(s\in\Delta^B\), and set \(\rho=\|r(s)\|_\infty\) and
\[
q=1+\rho,\qquad \bar x=x/q,\qquad \bar y_i=(y_i+\rho)/q.
\]
Since \(u\ge0\), we have \(0\le x_i\le q\) and hence \(\bar x\in[0,1]^n\).
The prefix residual and \(z_i\ge0\) give \(y_i+\rho\ge g_i(x)\).
Moreover \(qg_i(\bar x)=g_i(x)-W_i\rho\), so
\(\bar y_i\ge[g_i(\bar x)]_+\). Put
\(\theta=\operatorname{dist}_1(\bar x,\{0,1\}^n)\).
Because \(F\) is increasing in each \(y_i\), Lemma~\ref{lem:prefix}
gives \(F(\bar x,\bar y)\ge\psi(\bar x)\ge \theta/6\).
Since \(F(\bar x,\bar y)\ge0\), \(q\ge1\), \(0\le w^Tx\le BW\) on
\(\Delta^B\), and \(0\le w^T\bar x\le W\), the definition of \(F\) now
gives
\[
F(x,y)=qF(\bar x,\bar y)-\rho(w^Tx)(w^T\bar x)
                        -2\rho\sum_{i=2}^n w_i
\ge \frac\theta6-L\rho .
\]
Since the Subset Sum instance is infeasible, round \(\bar x\) to a
nearest binary vector \(\widehat x\). Since \(\|x-\bar x\|_\infty\le\rho\),
the three terms from \(\widehat x-\bar x\), \(\bar x-x\), and \(a^Tx-b\) give
\[
1\le |a^T\widehat x-b|\le (1+A)\rho+A\theta .
\]
Here \(|a^Tx-b|\le\rho\) by definition, and
\(\|a\|_1=A\) bounds the contribution of \(\bar x-x\) by \(A\rho\).
Since \(\|r(s)\|_2^2\ge\rho^2\) and \((1+A)/(6A)\le1\), we obtain
\[
\Phi(s)\ge \frac{1}{6A}-(L+1)\rho+M\rho^2
\ge \frac{1}{12A}
\]
by the choice of \(M\). By \eqref{eq:Gsimplex},
\(G(s)\ge \Lambda/2+1/(12A)=\tau+1/(24A)\).

\paragraph{Encoding length.}
Since \(W<4^n\), the numbers \(B\), \(L\), \(U\), \(M\), \(\Lambda\), and
the entries of \(Q\) and \(\tau\) have \(O(n+\log A+\log(|b|+1))\)
bits, so the reduction runs in polynomial time. The
threshold \(\tau\) therefore separates feasible from infeasible Subset
Sum instances, with a gap of at least \(1/(24A)\) between the upper
bound for yes instances and the lower bound for no instances.
\end{proof}

\begin{corollary}\label{cor:box}
The exact threshold problem with binary-encoded rational data for
quadratic minimization with a linear term over the unit box is NP-hard
even when the quadratic matrix has exactly one negative eigenvalue.
For \(n\ge2\), the reduction from Subset Sum with \(n\) integers uses
\(3n-2\) coordinates.
\end{corollary}

\begin{proof}
From a Subset Sum instance we construct a quadratic objective with a
linear term over a box. It must meet three requirements. Two come from
the target problem: (i) its quadratic matrix has exactly one negative
eigenvalue, and (ii) the feasible set is a unit box. The third comes
from the reduction: (iii) some feasible point has objective value zero
when the instance is feasible, and every feasible point has a positive
objective value when it is not. As in Theorem~\ref{thm:main},
the weights \(a_1\ge\cdots\ge a_n\) are positive integers with \(n\ge2\)
(\(n=1\) is handled as there) and the target \(b\) is an integer. We use \(w_i\), \(W_i\),
\(S_i\), \(g_i\), \(F\), and \(\psi\) from Lemma~\ref{lem:prefix}, and
put \(W=\sum_i w_i\) and \(A=\sum_i a_i\). We design the objective with
these requirements in mind and then verify (ii), (i), and the two halves
of (iii) in turn.

\paragraph{Construction.}
The objective consists of the core quadratic \(F\) and a penalty.
Linear terms are allowed here, so the square that homogenized \(\ell\)
in Theorem~\ref{thm:main} is not needed. For (i) and the binary part of
(iii), \(F\) is used as before. For the remaining part of (iii), we
penalize the residuals \(y-z-g(x)\) and \(a^Tx-b\); the box already
enforces \(0\le x_i\le1\), so the coordinates \(u\) and \(t\) are not
needed. For (ii), the prefix variables are bounded as
\(0\le y_i,z_i\le W_i\). Over \(x\in[0,1]^n\) and \(y,z\in\R^{n-1}\)
with these bounds, minimize
\[
F(x,y)+M_{\rm box}\bigl(\|y-z-g(x)\|_2^2+(a^Tx-b)^2\bigr),
\qquad M_{\rm box}=3A\bigl(2W+1/(6A)\bigr)^2 .
\]
For the no half of (iii), the weight \(M_{\rm box}\) makes the penalty
dominate the first-order error terms. The threshold is zero; in the
standard form \(x^TQx+c^Tx\), the constant term of the objective moves
to the right-hand side.

\paragraph{A unit box.}
We first verify (ii). The substitution \(y_i=W_i\hat y_i\), \(z_i=W_i\hat z_i\) maps the
feasible set onto \([0,1]^{3n-2}\). It is a congruence, so it leaves the
number of negative eigenvalues unchanged.

\paragraph{Exactly one negative eigenvalue.}
Next we verify (i). The quadratic part is
\(M_{\rm box}\bigl(\|y-z-\bar g(x)\|_2^2+(a^Tx)^2\bigr)-(w^Tx)^2\),
where \(\bar g_i(x)=S_i(x)+W_ix_i\) is the linear part of \(g_i\). Since \((w^Tx)^2\) is its
only negative square, its negative index is at most one. The positive
squares could still dominate \((w^Tx)^2\) in every direction, so we
exhibit a direction on which they vanish. Take
\(d_x=(a_2,-a_1,0,\ldots,0)\) as in Theorem~\ref{thm:main}, so that
\(a^Td_x=0\) and \(w^Td_x\ne0\), and choose \(d_y,d_z\) with
\(d_{y_i}-d_{z_i}=\bar g_i(d_x)\). The quadratic part then takes
the value \(-(w^Td_x)^2<0\).

\paragraph{Yes instances.}
For the first half of (iii), let \(x\) be a binary vector with
\(a^Tx=b\), and let \(y,z\) be the positive and negative parts of
\(g(x)\). They satisfy the bounds because
\(|g_i(x)|\le W_i\), and the objective vanishes.

\paragraph{No instances.}
For the second half of (iii), suppose the instance is infeasible. Let
\(\rho\) be the largest absolute residual, and let
\(\theta\) be the \(\ell_1\) distance from \(x\) to \(\{0,1\}^n\). Since \(y,z\ge0\), we have
\(y_i+\rho\ge[g_i(x)]_+\). As \(F\) is increasing in each \(y_i\),
Lemma~\ref{lem:prefix} gives
\[
F(x,y)\ge\psi(x)-2\rho\sum_{i=2}^n w_i\ge\frac\theta6-2W\rho .
\]
No rescaling is needed, since \(x\) already lies in the box. Rounding
\(x\) to a nearest binary vector gives \(1\le\rho+A\theta\). Hence the
objective is at least
\[
\frac1{6A}-\Bigl(2W+\frac1{6A}\Bigr)\rho+M_{\rm box}\rho^2
\ge\frac1{12A}>0 .
\]
Since \(W<4^n\), the numbers \(W_i\), \(M_{\rm box}\), and the entries of
the objective have polynomial bit length, so the reduction runs in
polynomial time.
\end{proof}

\section{The negative-eigenvalue boundary on the \(\ell_1\) ball}

Variable splitting relates the \(\ell_1\) unit ball to \(\Delta_{2N}\)
through the map \((u,v)\mapsto u-v\). The two minima below coincide
once this map is shown to preserve the objective, to send
\(\Delta_{2N}\) into the ball, and to be onto. The map preserves the objective, since
\((u,v)^T\bigl(\begin{smallmatrix}H&-H\\-H&H\end{smallmatrix}\bigr)(u,v)
=(u-v)^TH(u-v)\). It sends \(\Delta_{2N}\) into the ball, since
\(\|u-v\|_1\le e^Tu+e^Tv=1\). It is onto: given a ball point, take its
positive and negative parts and add the same nonnegative vector to both
so that their combined coordinate sum is one. Consequently,
\[
\min_{\|x\|_1\le1}x^THx
=
v_\Delta\left(\begin{pmatrix}H&-H\\-H&H\end{pmatrix}\right).
\]
The splitting also preserves the negative index. The block matrix is
zero on vectors of the form \((z,z)\) and is
orthogonally equivalent to \(2H\) on vectors of the form \((z,-z)\).
The latter subspace lies in the simplex tangent space. Thus splitting
preserves the negative index both in the ambient space and on the
tangent space. Every homogeneous ball problem is therefore a standard
quadratic program whose matrix has this block structure. Not every
standard quadratic program arises in this way: the matrices built in
Theorem~\ref{thm:main} do not have this structure, so Theorem~\ref{thm:main} does not by itself settle the ball
problem. The theorem below classifies this block-structured subclass of
StQP. With a linear term \(c^Tx\), the
lifted objective additionally contains \(c^T(u-v)\), so the quadratic
block alone does not represent the objective.

\begin{theorem}\label{thm:ball}
For homogeneous quadratic minimization over the \(\ell_1\) unit ball,
the exact rational threshold problem is polynomial-time solvable
when the objective matrix has at most one negative eigenvalue.
It is NP-hard when the matrix has exactly two negative eigenvalues.
\end{theorem}

\begin{proof}
For the first assertion, we reduce every threshold test to a single
rational convex quadratic program. A nonnegative threshold is met by
\(x=0\).
Consider a negative threshold \(-\alpha\), where \(\alpha>0\).
Rational symmetric elimination by congruence, with symmetric pivoting,
computes the inertia of \(H\). If \(H\succeq0\) the answer is no.
Otherwise the elimination writes \(H=P-\delta hh^T\), where \(P\succeq0\), \(h\), and
\(\delta>0\) are rational. In fact the rational congruence form
has one negative diagonal entry, which supplies the rank-one term.
All operations have polynomial bit complexity: Schur complement
entries are ratios of minors, and a nonsingular two-by-two pivot
can be diagonalized by a rational congruence. The key step uses
homogeneity to fix the scale along the negative direction \(h\), after
which only a convex problem remains. Indeed,
\[
\min_{\|x\|_1\le1}x^THx\le-\alpha
\quad\Longleftrightarrow\quad
\exists x\ne0:\ x^TPx+\alpha\|x\|_1^2\le\delta(h^Tx)^2 .
\]
A witness has \(h^Tx\ne0\), so dividing by \(h^Tx\) imposes
\(h^Tx=1\). The test is therefore a single rational convex QP:
minimize \(x^TPx+\alpha\eta^2\) subject to
\(h^Tx=1\), \(\zeta_i\ge x_i\), \(\zeta_i\ge-x_i\), and \(\eta\ge e^T\zeta\),
and compare its value with \(\delta\). We may add the rational bound
\(\eta\le 1+\delta/\alpha\) without removing any witness of objective
at most \(\delta\), since such a witness satisfies
\(\eta\le\sqrt{\delta/\alpha}\). The added bound makes the feasible set
compact whenever it is nonempty, as \(|x_i|\le \zeta_i\le \eta\).
The exact feasibility and value comparison are polynomial-time problems
by the polynomial solvability of rational convex quadratic
programming~\cite{KTK80}.

For hardness, we shift the matrix \(Q\) of Theorem~\ref{thm:main} so
that the standard quadratic program of Theorem~\ref{thm:main} reduces
to a ball problem, and then check that the shift adds exactly one
negative eigenvalue.
Take \(Q\) and a rational negative direction \(d\in e^\perp\) from
Theorem~\ref{thm:main}. To certify the second negative eigenvalue
later, choose a rational \(p_0\) with \(e^Tp_0=1\) and set
\(\bar p=p_0-\frac{d^TQp_0}{d^TQd}\,d\), so that \(e^T\bar p=1\) and
\(d^TQ\bar p=0\). Set
\[
H=Q-M_1ee^T,\qquad M_1>\max\{\max_{ij}|Q_{ij}|,\ \bar p^TQ\bar p\}.
\]
All entries of \(H\) are negative, so taking absolute values cannot
increase the objective. For every \(p\in\Delta_N\) we have
\(p^THp<0\). Hence on a nonnegative ray \(x=rp\),
\(0\le r\le1\), the objective \(r^2p^THp\) is minimized at \(r=1\).
Therefore
\[
\min_{\|x\|_1\le1}x^THx=v_\Delta(Q)-M_1.
\]
It remains to count negative eigenvalues. The negative rank-one update
gives at most two.
The vectors \(d\) and \(\bar p\) are linearly independent, since
\(e^Td=0\ne1=e^T\bar p\). In the basis \(d,\bar p\) of their span, the restriction is the diagonal
matrix with entries \(d^TQd\) and \(\bar p^TQ\bar p-M_1\), both strictly
negative. The off-diagonal term is zero because \(e^Td=0\) and
\(d^TQ\bar p=0\). Thus the negative index is exactly two. Computing \(M_1\)
and shifting the threshold by \(-M_1\) take polynomial time.
\end{proof}

\begin{corollary}\label{cor:l1}
The exact threshold problem with binary-encoded rational data for
quadratic minimization with a linear term over the \(\ell_1\) unit ball
is NP-hard even when the quadratic matrix has exactly one negative
eigenvalue.
\end{corollary}

\begin{proof}
A large linear term pushes the minimum onto the face \(e^Tx=1\) of the
ball, which is the simplex. For the instance \(Q\) of
Theorem~\ref{thm:main}, put
\(K=\max_{ij}|Q_{ij}|\) and choose a rational \(M_2>2K\).
For any ball point \(x\), there is a \(p\in\Delta_N\) with \(p\ge x\):
take the positive part of \(x\) and complete its sum to one.
Then \(\|p-x\|_1=1-e^Tx\) and
\[
p^TQp-x^TQx=(p-x)^TQ(p+x)
\le 2K(1-e^Tx).
\]
Hence \(x^TQx-M_2e^Tx\ge p^TQp-M_2+(M_2-2K)(1-e^Tx)\ge p^TQp-M_2\),
with equality for points of \(\Delta_N\). Therefore
\[
\min_{\|x\|_1\le1}\{x^TQx-M_2e^Tx\}=v_\Delta(Q)-M_2.
\]
Only the linear coefficient and threshold are changed, so the
negative index remains one.
\end{proof}

The homogeneous algorithm needs both of its hypotheses. With two
negative eigenvalues, the normalization fixes the scale along only one
negative direction, and the remaining problem is not convex. The
normalization \(h^Tx=1\) also relies on both sides of its threshold
inequality scaling quadratically.
Homogenizing a linear term with an auxiliary coordinate fixed to
one adds an affine equality to the ball domain and does not bring
the problem within the homogeneous theorem.
Besides these two hypotheses, the normalization uses only that the
feasible set is the unit ball of a norm with a polynomial-size linear
description, possibly intersected with the nonnegative orthant. For
homogeneous minimization over \([0,1]^N\) with \(H=P-\delta hh^T\) and a
threshold \(-\alpha<0\), a witness \(x\ge0\) satisfies
\(x^TPx+\alpha\|x\|_\infty^2\le\delta(h^Tx)^2\) as in the proof of
Theorem~\ref{thm:ball}, and scaling it by \(1/|h^Tx|\) keeps it
nonnegative. The test therefore asks whether
\[
\min\bigl\{x^TPx+\alpha\eta^2:\ h^Tx=\pm1,\ 0\le x_i\le\eta\ (i=1,\ldots,N)\bigr\}\le\delta
\]
for one of the two signs, an infeasible program having value \(+\infty\).
These convex quadratic programs are bounded below, so their minima are
attained and computable exactly~\cite{KTK80}.
Over \([-1,1]^N\) the constraints become \(-\eta\le x_i\le\eta\), and by
symmetry the sign \(+1\) suffices. Hence both box problems are
polynomial-time solvable with at most one negative eigenvalue, and the
linear term in Corollary~\ref{cor:box} cannot be dropped unless
\(\mathrm P=\mathrm{NP}\).

\section{Copositivity}

Since \(e^Tp=1\) on \(\Delta_N\) and every nonzero \(x\ge0\) can be
scaled into \(\Delta_N\), \(v_\Delta(Q)\le\tau\) holds exactly when
\(Q-\tau ee^T\) is not strictly copositive. We show that one negative
eigenvalue makes copositivity easy to decide, and that the matrices
\(Q-\tau ee^T\) of Theorem~\ref{thm:main} have two.

\begin{lemma}\label{lem:cop1}
Let \(C\) be a rational symmetric matrix with at most one negative
eigenvalue. Then copositivity and strict copositivity of \(C\) can be
decided in polynomial time.
\end{lemma}

\begin{proof}
Rational symmetric elimination, as in the proof of Theorem~\ref{thm:ball},
writes \(C=P-\delta hh^T\) with \(P\succeq0\) and \(\delta\ge0\). The
matrix is not strictly copositive exactly when some nonzero \(x\ge0\)
satisfies \(x^TPx\le\delta(h^Tx)^2\). Such an \(x\) either satisfies
\(h^Tx=0\) and \(Px=0\), which after scaling to \(e^Tx=1\) is a linear
feasibility problem, or can be scaled to \(h^Tx=1\) or \(h^Tx=-1\); in
the latter cases the test compares \(\delta\) with the minima of
\(x^TPx\) over \(\{x\ge0:h^Tx=1\}\) and \(\{x\ge0:h^Tx=-1\}\). The matrix
is not copositive exactly when some \(x\ge0\) satisfies
\(x^TPx<\delta(h^Tx)^2\); such an \(x\) has \(h^Tx\ne0\), so the test
compares \(\delta\) strictly with the same two minima. These convex
quadratic programs are bounded below, so their minima are attained when
they are feasible and are computable exactly in polynomial
time~\cite{KTK80}.
\end{proof}

\begin{lemma}\label{lem:two}
In the instances constructed in the proof of Theorem~\ref{thm:main},
\(\tau>0\) and \(Q-\tau ee^T\) has exactly two negative eigenvalues.
\end{lemma}

\begin{proof}
We use the notation of that proof; clearly \(\tau=\Lambda/2+1/(24A)>0\).
For every \(v\), \(v^T(Q-\tau ee^T)v=B^2\bigl(G(v)-\tau\sigma(v)^2\bigr)\),
and subtracting \(\tau\sigma^2\) adds one negative square to \(G\), so
there are at most two negative eigenvalues. Conversely, take the
negative direction \(d\) found there and a vector
\(s=(x,u,y,z,t)\in\R^{4n-1}\), not necessarily nonnegative, with
\(r_{\rm hom}(s)=0\), \(\sigma(s)=1\), and \(\ell(s)=-\Lambda\). For
instance, take \(x=(b/a_1,0,\ldots,0)\) and \(y_3=\cdots=y_n=0\), solve
\(\ell(s)=-\Lambda\) for \(y_2\), and then determine \(u\), \(z\), and
\(t\) from \(r_{\rm hom}(s)=0\) and \(\sigma(s)=1\).
The vectors \(d\) and \(s\) are linearly independent, since
\(\sigma(d)=0\ne1=\sigma(s)\). In the basis \(d,s\) of their span,
\(G-\tau\sigma^2\) has diagonal entries \(-(w^Td_x)^2\) and
\(-(w^Tx)^2-\tau\) and off-diagonal entry \(-(w^Td_x)(w^Tx)\), so its
determinant is \(\tau(w^Td_x)^2>0\) and it is negative definite there.
\end{proof}

\begin{remark}\label{rem:cop}
For a matrix with exactly
one negative eigenvalue, Jargalsaikhan~\cite[Proposition~3.1 and
Theorem~3.2]{Jar13} tests copositivity and strict copositivity by two
convex programs, written for strict copositivity as second-order cone
programs, and Cui, Chang, Hong, and Pang~\cite[Section~5.2]{CCHP20} test
copositivity on a polyhedral cone by two convex quadratic programs; both
start from a spectral decomposition. Ding~\cite[Theorem~4.3.1]{Din96}
gave a polynomial-time test of copositivity on a polyhedral cone for
integral matrices with one negative eigenvalue under a full-rank
assumption. Lemma~\ref{lem:cop1} is an exact rational test that also
allows singular matrices. By Lemma~\ref{lem:cop1}, the threshold problem
is polynomial-time solvable whenever \(Q-\tau ee^T\) has at most one
negative eigenvalue, for instance when \(Q\) has one negative eigenvalue
and \(\tau\le0\). This contains the first assertion of
Theorem~\ref{thm:ball}: for the block matrix of the splitting only
\(\tau<0\) requires a test, and then subtracting \(\tau ee^T\) adds a
positive semidefinite term. By Lemma~\ref{lem:two}, the hard instances
of Theorem~\ref{thm:main} have a positive threshold, at which
\(Q-\tau ee^T\) has two negative eigenvalues. Cui, Chang, Hong, and
Pang~\cite{CCHP20} extend their test to two negative eigenvalues by
parametric convex quadratic programming and expect this scheme to take
exponential time; Corollary~\ref{cor:cop} below shows that on the
nonnegative orthant the decision problem with two negative eigenvalues
is co-NP-complete.
\end{remark}

\begin{corollary}\label{cor:cop}
For rational symmetric matrices with at most one negative eigenvalue,
copositivity and strict copositivity can be decided in polynomial time.
For rational symmetric matrices with exactly two negative eigenvalues,
deciding either property is co-NP-complete.
\end{corollary}

\begin{proof}
The first assertion is Lemma~\ref{lem:cop1}. For the second, take the
matrix \(Q-\tau ee^T\) built from a Subset Sum instance by
Theorem~\ref{thm:main}. It is computed in polynomial time and has
exactly two negative eigenvalues by Lemma~\ref{lem:two}. If the instance
is feasible, some \(p\in\Delta_N\) has
\(p^T(Q-\tau ee^T)p=p^TQp-\tau<0\), so the matrix is not copositive. If
it is infeasible, every \(p\in\Delta_N\) has
\(p^T(Q-\tau ee^T)p\ge1/(24A)\), where \(A=\sum_i a_i\) as in
Theorem~\ref{thm:main}, and scaling gives \(x^T(Q-\tau ee^T)x>0\) for
every nonzero \(x\ge0\), so the matrix is strictly copositive. Hence both
properties hold exactly for the infeasible instances. Both problems lie
in co-NP: a matrix that is not copositive has a polynomial-size rational
certificate \(x\ge0\) with negative value~\cite{MK87}; deciding that a
matrix is not strictly copositive is a threshold problem for quadratic
programming over the simplex, which is in NP~\cite{Vav90}; and the
number of negative eigenvalues is computed by rational symmetric
elimination.
\end{proof}

\section{Concluding remarks}
The threshold comparison for StQP is governed by the form
\(Q-\tau ee^T\). For the sign-split StQP arising from homogeneous
optimization on the \(\ell_1\) ball, the zero value is feasible.
Only negative thresholds require computation, and subtracting
\(\tau ee^T\) then adds a positive semidefinite term.
A separate question is whether the one-negative-direction StQP
hardness can be strengthened to strong NP-hardness. Our construction
uses geometrically increasing weights and establishes hardness in the
binary encoding model.

\end{document}